\documentclass[11pt,a4paper]{article}
\usepackage[margin=25mm]{geometry}
\usepackage{amsmath,amssymb,amsthm,mathtools}
\usepackage{microtype,aliascnt,tikz}
\usepackage[colorlinks=true,linkcolor=blue,citecolor=blue,urlcolor=blue]{hyperref}
\usepackage[nameinlink,noabbrev]{cleveref}
\hypersetup{pdftitle={Exact ReLU realization of lattice refinement via periodization},pdfauthor={Tsogtgerel Gantumur},pdfkeywords={ReLU networks; refinement operators; periodization; lattice endomorphisms; residual memory; nonautonomous refinement}}

\newtheorem{theorem}{Theorem}[section]
\newaliascnt{lemma}{theorem}
\newtheorem{lemma}[lemma]{Lemma}
\aliascntresetthe{lemma}
\newaliascnt{proposition}{theorem}
\newtheorem{proposition}[proposition]{Proposition}
\aliascntresetthe{proposition}
\newaliascnt{corollary}{theorem}

\aliascntresetthe{corollary}
\theoremstyle{definition}
\newaliascnt{example}{theorem}
\newtheorem{example}[example]{Example}
\aliascntresetthe{example}
\theoremstyle{remark}
\newaliascnt{remark}{theorem}
\newtheorem{remark}[remark]{Remark}
\aliascntresetthe{remark}

\newcommand{\R}{\mathbb R}
\newcommand{\Z}{\mathbb Z}
\newcommand{\T}{\mathbb T}
\newcommand{\supp}{\operatorname{supp}}
\newcommand{\ReLU}{\operatorname{ReLU}}
\newcommand{\clip}{\operatorname{clip}}
\newcommand{\width}{\operatorname{width}}
\newcommand{\depth}{\operatorname{depth}}
\newcommand{\norm}[1]{\lVert #1\rVert}
\newcommand{\PP}{\mathcal P}
\newcommand{\FF}{\mathcal F}
\newcommand{\MM}{\mathcal M}

\title{Exact ReLU realization of lattice refinement via periodization}
\author{Tsogtgerel Gantumur\\[0.3em]{\small McGill University}\\{\small National University of Mongolia}}
\date{December 2026}

\begin{document}
\maketitle

\begin{abstract}
We construct exact ReLU realizations of lattice refinement iterates by periodization. The translates of a compactly supported profile are stored in one finite vector, indexed by the cosets of a sufficiently sparse sublattice. Each homogeneous refinement step becomes multiplication by a matrix independent of the evaluation point, followed by componentwise clipping, which restores the support. For affine cascades with stage-dependent masks and forcing, this gives a second proof of the realization theorem of the author and Bolorkhuu, with the same width, depth and coefficient estimates. We compare the storage and clipping costs of several sublattices. For homogeneous cascades we give a two-pass evaluation that avoids reversing the residual orbit. For affine cascades we show that two real memory coordinates suffice for this reversal in every dimension, and that one is insufficient for continuous injective product lifts of a nontrivial torus covering.
\end{abstract}

\medskip
\noindent\textbf{2020 Mathematics Subject Classification.} Primary 41A30; Secondary 68T07, 42C40.

\smallskip
\noindent\textbf{Keywords.} ReLU networks; refinement operators; periodization; lattice endomorphisms; residual memory; nonautonomous refinement.

\section{Introduction}

Let \(\Lambda\subset\R^d\) be a full-rank lattice, that is, \(\Lambda=Y\Z^d\) for some invertible real \(d\times d\) matrix \(Y\). Let \(A:\R^d\to\R^d\) be a linear map with \(A\Lambda\subset\Lambda\), so that it induces an endomorphism of the lattice. We assume that \(A\) is expansive, meaning that all its eigenvalues have modulus greater than one. We fix an output dimension \(p\ge1\) and a nonempty finite set \(J_*\subset\Lambda\). For each \(r\ge0\), let \(C_\lambda^{[r]}\in\R^{p\times p}\), \(\lambda\in J_*\), and \(B_r:\R^d\to\R^p\). We consider the refinement operators
\begin{equation}
\label{eq:operators}
 (V_rg)(t)=\sum_{\lambda\in J_*}C_\lambda^{[r]}g(At-\lambda),
 \qquad W_rg=V_rg+B_r,
\end{equation}
and the iterates \(\gamma_0=f\), \(\gamma_{r+1}=W_r\gamma_r\). The seed \(f\) and all \(B_r\) are continuous piecewise linear (CPwL) maps supported in one compact set \(K\subset\R^d\). We are interested in exact ReLU realizations of \(\gamma_n\) whose width stays fixed and whose depth grows linearly with \(n\), although the number of affine pieces of \(\gamma_n\) can grow exponentially.

The quotient \(\R^d/\Lambda\), in which points differing by a lattice vector are identified, is a \(d\)-dimensional torus. We call it the residual torus, and its points residual points. In the usual vectorization, the values of a profile at the translates of a residual point are collected in a finite vector, using a representative in a fixed fundamental cell. A refinement step is then a matrix action on this vector, accompanied by the map \([x]\mapsto[Ax]\) of the torus. The matrix depends discontinuously on the position of the representative in the cell, whereas a ReLU network realizes a continuous function.

In joint work with Bolorkhuu \cite[Theorem~6.4]{atlas}, we resolved this difficulty by representing the cascade in finitely many local charts of the residual torus and switching between descriptions that agree on overlaps. For prescribed seed and forcing networks of uniformly bounded width and depth, the construction gives fixed width and depth linear in the number of stages. The estimates also account for the individual network complexities and give uniform coefficient bounds in the stationary case.

In this paper we remove the dependence of the matrix on the residual point. We take a sublattice \(\Gamma\subset\Lambda\) with \(A\Gamma\subset\Gamma\), pass to the larger torus \(\R^d/\Gamma\), and replace each profile by its periodization over \(\Gamma\). The values of a periodized profile at the translates of a point form a finite vector indexed by \(\Lambda/\Gamma\), and the matrix of a refinement step depends only on the mask and the dilation. Refinement of a periodized profile introduces extra translated copies of the refined function. When \(\Gamma\) is sufficiently sparse, the copies are separated and the unwanted ones can be removed by componentwise clipping, as illustrated in \Cref{fig:clipping}. This leads to a second proof of the realization theorem of \cite{atlas}, with the same width, depth and coefficient estimates (\Cref{thm:main}). The chart-dependent transport is no longer needed, and physical evaluation uses only one slot of the final profile vector.

The choice of \(\Gamma\) affects the size of the profile vector and the number of clipping operations. In \Cref{sec:smaller-period} we compare three versions of the localization, and for a shear dilation we find the smallest index \([\Lambda:\Gamma]\) allowed by each of the corresponding separation conditions.

For affine refinement, the profile vectors are computed along the residual orbit in reverse order. As in \cite{atlas,affine1d}, additional memory coordinates make this reversal possible. The memory used in \cite{atlas} has \(2d\) real coordinates in dimension \(d\). We show in \Cref{prop:two-memory} that two suffice for both constructions. A single real coordinate is impossible for a continuous injective product lift, that is, for a continuous injective map of the form \((y,s)\mapsto([Ay],h(y,s))\) with \(s\) in a compact subset of \(\R\). In the homogeneous case, the evaluation by two forward passes in \Cref{ss:forward-adjoint} uses no memory coordinates.

The binary refinement result of Daubechies et al.\ \cite{refinable} and the polygonal controllers of \cite{loop} underlie the earlier homogeneous constructions. Residual memory for affine refinement was introduced in \cite{affine1d}. We refer to \cite{atlas} for the relation to the earlier realization results and for the general lattice geometry. Periodization of scaling functions is standard in periodic wavelet theory \cite{plonkatasche}. The cyclic mask matrices in the scalar dyadic case are transposes of \(2\)-circulant matrices \cite{gcirculants}. The finite Fourier transform of the cyclic profile vector gives samples of the Zak transform, which also gives a description of the cascade operator \cite[Section~4]{jorgensen}. Here a single period lattice is used throughout the compactly supported cascade, with the support restored after each step.

We use the term CPwL for maps that are affine on the cells of a locally finite polyhedral subdivision and continuous across the cells. All vector norms in the estimates below are max norms, with the induced norm for matrices. Write \(m_r=\max_{\lambda\in J_*}\norm{C_\lambda^{[r]}}_{\infty\to\infty}\) and \(\norm{g}_\infty=\sup_t\norm{g(t)}_\infty\). We adopt the network conventions of \cite{atlas}: the output layer is affine, and width and depth count the largest hidden-layer dimension and the number of hidden layers, respectively. Prescribed networks have at least one hidden layer.

Sections~\ref{sec:vectorization} and~\ref{sec:periodization} develop the cyclic representation and support localization. Section~\ref{sec:proof} gives the resulting realization theorem. Section~\ref{sec:smaller-period} discusses the choice of period lattice, including quantitative comparisons for the shear dilation. Sections~\ref{ss:forward-adjoint} and~\ref{sec:memory} treat forward adjoint evaluation and the memory dimension, respectively.

\section{Vectorization and periodization}
\label{sec:vectorization}

Consider first a scalar dyadic refinement operator
\[
 (Vg)(t)=\sum_{\lambda=0}^L C_\lambda g(2t-\lambda),
\]
where \(L\) is a positive integer and \(g\) is continuous and supported in \([0,L]\). The same interval contains the support of \(Vg\). In the usual vectorization, as in \cite{refinable,loop}, we put
\[
 G_g(x)=(g(x+k))_{k=0}^{L-1},\qquad 0\le x<1.
\]
Writing \(2x=R(x)+i(x)\), where \(R(x)\in[0,1)\) and \(i(x)\in\{0,1\}\), we obtain
\[
 G_{Vg}(x)=T_{i(x)}G_g(R(x)),\qquad
 (T_i)_{kj}=C_{2k+i-j},
\]
with coefficients outside the mask set taken to be zero. The digit-dependent matrix accounts for the change of the integer translates when \(2x\) is brought back into the unit interval.

If instead we form the infinite vector \(H_g(x)=(g(x+\mu))_{\mu\in\Z}\), for all \(x\in\R\), we have
\[
 H_{Vg}(x)_\mu=\sum_{\lambda=0}^L C_\lambda H_g(2x)_{2\mu-\lambda}.
\]
Here the matrix is independent of \(x\), but the indices of the nonzero components of \(H_g(x)\) cannot be confined to a fixed finite set as \(x\) varies over \(\R\). We can obtain a finite vector while retaining the same index rule by first periodizing \(g\). For a positive integer \(q\), put
\[
 (P_qg)(x)=\sum_{\nu\in q\Z}g(x-\nu),\qquad
 U_g(x)_c=(P_qg)(x+c),\quad c\in\Z/q\Z.
\]
Equivalently, each component of \(U_g(x)\) is the sum of the components of \(H_g(x)\) with indices in the corresponding residue class. For \(h=P_qg\), periodicity gives
\begin{equation}
\label{eq:cyclic-dyadic}
 ((Vh)(x+c))_{c\in\Z/q\Z}=M_q U_g(2x),\qquad
 (M_q w)_c=\sum_{\lambda=0}^L C_\lambda w_{2c-\lambda\bmod q}.
\end{equation}
The point \(x\) now belongs to the circle \(\R/q\Z\), which covers the original residual circle \(\R/\Z\) with degree \(q\).

\begin{example}[Scalar dyadic refinement]
\label{ex:dyadic}
For the two-tap mask
\[
 Vg(t)=ag(2t)+bg(2t-1),
\]
with \(g\) supported in \([0,1]\), the ordinary vectorization has one component and selects between the coefficients \(a\) and \(b\). With period \(q=3\), the periodized state and its matrix in \eqref{eq:cyclic-dyadic} are
\[
 U_g(x)=\begin{pmatrix}P_3g(x)\\P_3g(x+1)\\P_3g(x+2)\end{pmatrix},\qquad
 M_3=\begin{pmatrix}
 a&0&b\\
 0&b&a\\
 b&a&0
 \end{pmatrix}.
\]
The matrix has the same entries at every point of the residual circle of length three. However, at \(t=7/4\) we have \(P_3(Vg)(t)=0\), whereas \(V(P_3g)(t)=ag(1/2)\), which may be nonzero. With period one, the difficulty is more pronounced: the two mask contributions combine to give \((a+b)P_1g(2t)\). Even though \(P_1g\) retains the values of \(g\) on the unit interval, refinement of this periodic function does not in general give the desired refinement there.
\end{example}

The discrepancy in the example is described by a general identity. For a full-rank lattice \(\Gamma\subset\R^d\) and a compactly supported function \(g\), let
\begin{equation}
\label{eq:periodize}
 (P_\Gamma g)(x)=\sum_{\nu\in\Gamma}g(x-\nu).
\end{equation}
We abbreviate \(P_{q\Lambda}\) by \(P_q\), in agreement with the notation above.
If \(Vg=\sum_{\lambda\in J_*}C_\lambda g(A\cdot-\lambda)\), then
\begin{equation}
\label{eq:period-lattice-change}
 VP_\Gamma g=P_{A^{-1}\Gamma}(Vg),\qquad
 P_\Gamma(Vg)=VP_{A\Gamma}g.
\end{equation}
Indeed, in the sum defining \(VP_\Gamma g\), the terms with translate \(\nu\) give \((Vg)(x-A^{-1}\nu)\). In the dyadic case, we have \(VP_qg=P_{q/2}(Vg)\), where the subscript \(q/2\) denotes the period length. The matrix identity \eqref{eq:cyclic-dyadic} concerns \(V(P_qg)\), whereas the profile vector needed at the next stage is formed from \(P_q(Vg)\). The remaining task is to restore the chosen period lattice after refinement.

The index rule in \eqref{eq:cyclic-dyadic} extends to the general lattice setting. Let \(\Gamma\subset\Lambda\) be a finite-index sublattice with \(A\Gamma\subset\Gamma\), and let \(\mathcal C\subset\Lambda\) be representatives of the cosets of \(\Gamma\) in \(\Lambda\), including zero. Define \(U_g(x)_c=P_\Gamma g(x+c)\) for \(c\in\mathcal C\), and let \(\kappa(c,\lambda)\in\mathcal C\) be the representative of \(Ac-\lambda\). By periodicity we have
\begin{equation}
\label{eq:address}
 P_\Gamma g(A(x+c)-\lambda)=U_g(Ax)_{\kappa(c,\lambda)}.
\end{equation}
Thus the mask acts by a fixed matrix on a vector with \([\Lambda:\Gamma]\) slots, each containing a value in \(\R^p\). Since \(A\Gamma\subset\Gamma\), the matrix is the same for every choice of the representatives, up to the corresponding relabeling of the slots. The map induced by \(A\) on the enlarged torus \(\R^d/\Gamma\) covers the map of the residual torus. The index rule involves only the linear map \(A\) and the mask shifts, also when \(A\) couples the coordinates.

In Sections~\ref{sec:periodization} and~\ref{sec:proof} we take \(\Gamma=q\Lambda\) with an integer \(q\ge2\), which gives \(q^d\) slots. In this case the maps induced by \(A\) on \(\R^d/q\Lambda\) and \(\R^d/\Lambda\) are conjugate by the rescaling \([x]_{q\Lambda}\mapsto[x/q]_\Lambda\). The change of coordinates \(t=Yx\), where \(\Lambda=Y\Z^d\), replaces \(A\) by \(Y^{-1}AY\in\Z^{d\times d}\), the mask support by \(Y^{-1}J_*\), and \(g(t)\) by \(g(Yx)\).
It is enough to work with \(\Lambda=\Z^d\). The affine coordinate changes at the input and at the seed and forcing networks have fixed cost. We use the same notation for the transformed data. In these coordinates we take \(\mathcal C=\{0,\ldots,q-1\}^d\).

The cyclic vector can also be described in the geometric language of \cite{atlas}. This description is not used in the proofs below.

\begin{remark}[Relation to the residual local system]
\label{rem:local-system}
In \cite[Section~2.5]{atlas}, the infinite vector \(H_g(x)=(g(x+\mu))_{\mu\in\Lambda}\) defines a section of the residual local system over \(\R^d/\Lambda\), whose elements are classes of pairs under
\[
 (x,w)\sim\bigl(x+\kappa,(w_{\mu+\kappa})_{\mu\in\Lambda}\bigr),\qquad \kappa\in\Lambda.
\]
Summing the components of \(w\) over each coset of \(\Gamma\) gives a vector indexed by \(\Lambda/\Gamma\), which is unchanged when \(\kappa\in\Gamma\). This defines a compression of the pullback of the local system to \(\R^d/\Gamma\), and \(U_g\) is the image of the section determined by \(g\). Suppose that \(\Omega\) is compact with \((\Omega-\Omega)\cap\Gamma=\{0\}\), and that \(w_\mu=0\) whenever \(x+\mu\notin\Omega\), as in the support-controlled fibers of \cite[Definition~2.8]{atlas}. Then at most one nonzero component belongs to each coset. Hence the compression is injective on such fiber elements and preserves the max norm.
\end{remark}

\section{Localization by clipping}
\label{sec:periodization}

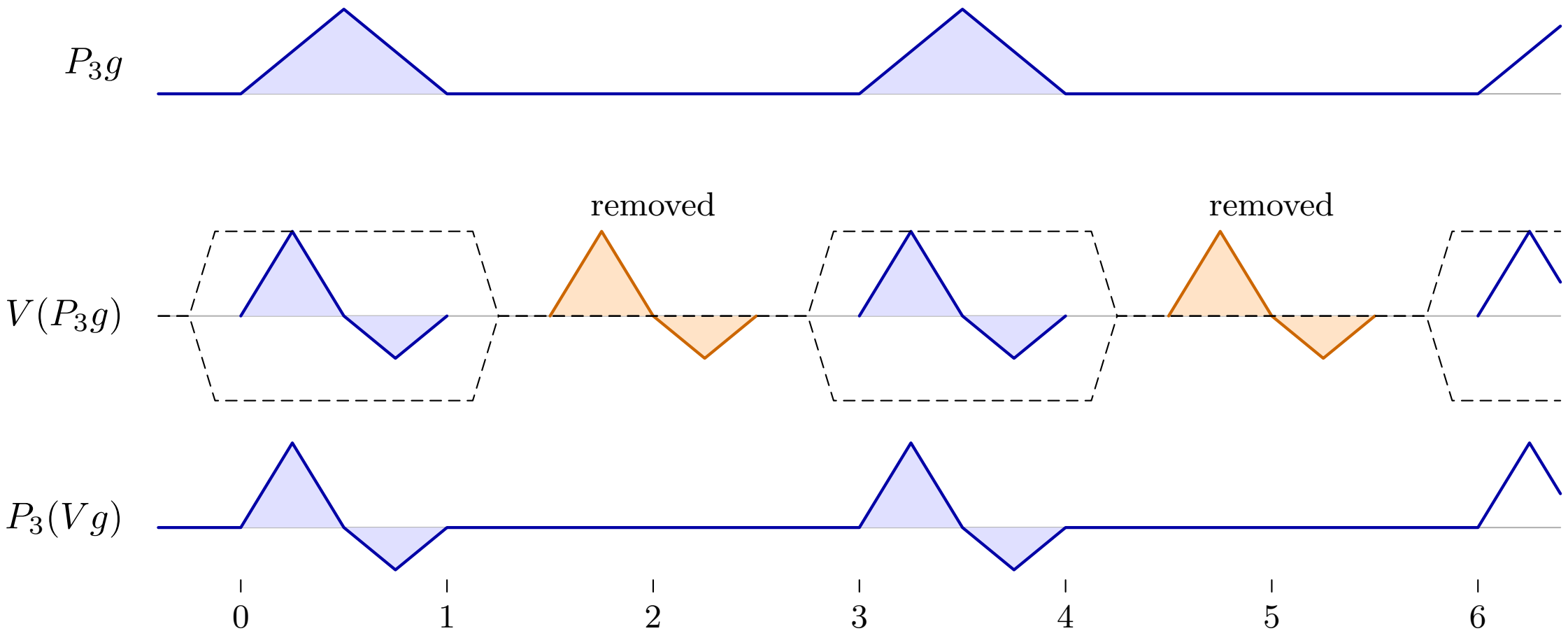
\begin{figure}[t]
\centering
\begin{tikzpicture}[x=1.95cm,y=0.8cm,font=\small,line cap=round,line join=round]
 \begin{scope}[yshift=0cm]
  \draw[gray!60] (-0.4,0)--(6.4,0);
  \foreach \s in {0,3}{\fill[blue!12] (\s,0)--(\s+0.5,1)--(\s+1,0)--cycle;}
  \draw[blue!65!black,thick] (-0.4,0)--(0,0)--(0.5,1)--(1,0)--(3,0)--(3.5,1)--(4,0)--(6,0)--(6.4,0.8);
  \node[anchor=east] at (-0.5,0.35) {$P_3g$};
 \end{scope}
 \begin{scope}[yshift=-2.1cm]
  \draw[gray!60] (-0.4,0)--(6.4,0);
  \foreach \s in {0,3}{\fill[blue!12] (\s,0)--(\s+0.25,1)--(\s+0.5,0)--(\s+0.75,-0.5)--(\s+1,0)--cycle;}
  \foreach \s in {1.5,4.5}{\fill[orange!22] (\s,0)--(\s+0.25,1)--(\s+0.5,0)--(\s+0.75,-0.5)--(\s+1,0)--cycle;
   \draw[orange!80!black,thick] (\s,0)--(\s+0.25,1)--(\s+0.5,0)--(\s+0.75,-0.5)--(\s+1,0);}
  \foreach \s in {0,3}{\draw[blue!65!black,thick] (\s,0)--(\s+0.25,1)--(\s+0.5,0)--(\s+0.75,-0.5)--(\s+1,0);}
  \draw[blue!65!black,thick] (6,0)--(6.25,1)--(6.4,0.4);
  \foreach \e in {1,-1}{
   \draw[densely dashed] (-0.4,0)--(-0.25,0)--(-0.125,\e)--(1.125,\e)--(1.25,0)--(2.75,0)--(2.875,\e)--(4.125,\e)--(4.25,0)--(5.75,0)--(5.875,\e)--(6.4,\e);}
  \node[anchor=east] at (-0.5,0) {$V(P_3g)$};
  \node[font=\footnotesize,anchor=south] at (2,1.02) {removed};
  \node[font=\footnotesize,anchor=south] at (5,1.02) {removed};
 \end{scope}
 \begin{scope}[yshift=-4.1cm]
  \draw[gray!60] (-0.4,0)--(6.4,0);
  \foreach \s in {0,3}{\fill[blue!12] (\s,0)--(\s+0.25,1)--(\s+0.5,0)--(\s+0.75,-0.5)--(\s+1,0)--cycle;}
  \draw[blue!65!black,thick] (-0.4,0)--(0,0)--(0.25,1)--(0.5,0)--(0.75,-0.5)--(1,0)--(3,0)--(3.25,1)--(3.5,0)--(3.75,-0.5)--(4,0)--(6,0)--(6.25,1)--(6.4,0.4);
  \node[anchor=east] at (-0.5,0.1) {$P_3(Vg)$};
  \foreach \k in {0,...,6}{\draw (\k,-0.62)--(\k,-0.76); \node[below,font=\footnotesize] at (\k,-0.76) {$\k$};}
 \end{scope}
\end{tikzpicture}
\caption{Localization by clipping in \Cref{ex:dyadic} with \(q=3\).}
\label{fig:clipping}
\end{figure}

Return to the scalar dyadic operator with mask in \(\{0,\ldots,L\}\). The period-lattice identity \eqref{eq:period-lattice-change} shows that \(V(P_qg)\) is obtained by placing copies of \(Vg\) at intervals of length \(q/2\). If \(q>2L\), the copies of the support window \([0,L]\) are separated by gaps of length \(q/2-L\). To obtain \(P_q(Vg)\), we need to keep every other copy. Choose a \(q\)-periodic CPwL function \(\theta\) with values in \([0,1]\), equal to one on \([0,L]+q\Z\) and zero on \([q/2,q/2+L]+q\Z\), with transitions in the gaps.

For \(h\ge0\), we use the scalar clipping map \(\clip(v;h)=\max(-h,\min(v,h))\), acting componentwise on vectors. It has a fixed finite ReLU realization, since
\[
 \clip(v;h)=-h+\ReLU(2h-\ReLU(h-v)).
\]
We have \(\clip(v;0)=0\), \(\clip(v;h)=v\) when \(|v|\le h\), and \(\clip(av;ah)=a\clip(v;h)\) for \(a\ge0\). For \(S'\ge\norm{Vg}_\infty\), the scalar dyadic construction just described gives
\[
 P_q(Vg)(y)=\clip(V(P_qg)(y);S'\theta(y)).
\]
In the transition regions, the input to the clip is zero. Hence the height of the clip can depend only on a bound on the magnitude of the refined profile, without using its Lipschitz constant.

\Cref{fig:clipping} shows the localization for \Cref{ex:dyadic} with \(q=3\), \(a=1\), \(b=-1/2\) and the tent \(g(t)=\max(0,1-|2t-1|)\). Here \(\norm{Vg}_\infty=1\), so we can take \(S'=1\). Refinement of \(P_3g\) places copies of \(Vg\) at intervals of length \(3/2\), and clipping between the dashed graphs of \(\pm\theta\) removes every other copy.

The choice \(q=2L+1\) suffices, and gives \(2L+1\) scalar slots in place of the \(L\) slots in the ordinary vectorization. If \(q<L\), periodization of the original profile may already superpose values from different translates. For \(L\le q<2L\), the original copies have disjoint interiors but the refined copies may overlap. The borderline \(q=2L\) gives touching refined support windows, so there is no positive gap in which to place the clipping transition. The variant in \Cref{sec:smaller-period} separates individual mask contributions before summation and can use a smaller period.

We next give the support and separation conditions that make the same construction work for general lattice endomorphisms and affine refinement.

By \cite[Proposition~2.6]{atlas} there is a common compact support window \(\Omega\) containing the data support \(K\) and satisfying
\begin{equation}
\label{eq:invariance}
 A^{-1}(\Omega+J_*)\subset\Omega.
\end{equation}
For example, an adapted norm with \(\norm{A^{-1}}_*<1\) gives a sufficiently large invariant ball. Induction gives \(\supp\gamma_r\subset\Omega\) at every stage. The construction below only uses a common invariant window and an invertible lattice endomorphism.

Choose two coordinate boxes \(Q_0,Q_1\) with \(\Omega\subset\operatorname{int} Q_0\) and \(Q_0\subset\operatorname{int} Q_1\). Choose an integer \(q\ge2\) large enough that
\begin{equation}
\label{eq:separation}
 (Q_1-Q_1)\cap q\Z^d=\{0\},\qquad
 (\Omega-AQ_1+J_*)\cap(q\Z^d\setminus\{0\})=\varnothing.
\end{equation}
Both sets on the left are bounded before intersection with the lattice. The first condition separates the translates of \(Q_1\). The second implies that for \(s\in Q_1\) and \(\lambda\in J_*\), no nonzero translate of \(As-\lambda\) by \(q\Z^d\) belongs to \(\Omega\).

Fix \(q\Z^d\)-periodic CPwL maps \(\sigma:\R^d\to\R^d\) and \(\theta:\R^d\to[0,1]\) such that
\begin{equation}
\label{eq:lift}
 \sigma(s)=s\quad(s\in Q_1),\qquad
 \theta=1\text{ on }Q_0+q\Z^d,\qquad
 \theta=0\text{ off }\operatorname{int}Q_1+q\Z^d.
\end{equation}
For instance, each coordinate of \(\sigma\) may be chosen to be the identity on the corresponding interval of \(Q_1\), joined by a straight line to its initial value over the remainder of one period. Take \(\theta\) to be the minimum of the periodic univariate plateaus for the corresponding pairs of nested intervals. These periodic maps have locally finitely many affine pieces. We will realize them as functions of a finite-dimensional torus state.

By the first separation condition, at each point at most one summand in \eqref{eq:periodize} can be nonzero for a function supported in \(\Omega\), so \(\norm{P_qg}_\infty=\norm{g}_\infty\). The following identities give the seed readout and the refinement step on the fixed period lattice.

\begin{lemma}[Periodized refinement]
\label{lem:periodization}
Let \(g,B\) be bounded functions supported in \(\Omega\), and let \(Vg=\sum_{\lambda\in J_*}C_\lambda g(A\cdot-\lambda)\). If \(S\ge\norm{g}_\infty\) and \(S'\ge\norm{Vg+B}_\infty\), then for every \(y\in\R^d\),
\begin{align}
 P_qg(y)&=\clip(g(\sigma(y));S\theta(y)),\label{eq:seed-period}\\
 P_q(Vg+B)(y)&=\clip\Bigl(\sum_{\lambda\in J_*}C_\lambda P_qg(Ay-\lambda)
                    +B(\sigma(y));S'\theta(y)\Bigr).\label{eq:step-period}
\end{align}
\end{lemma}
\begin{proof}
When \(\theta(y)=0\), both periodized profiles vanish because of \eqref{eq:invariance} and \eqref{eq:lift}. Otherwise write \(y=s+\nu\) with \(s\in\operatorname{int}Q_1\) and \(\nu\in q\Z^d\). By \eqref{eq:separation}, \(P_qg(y)=g(s)\) and \(\sigma(y)=s\). Also \(A\nu\in q\Z^d\), and the second condition of \eqref{eq:separation} gives
\[
 P_qg(Ay-\lambda)=P_qg(As-\lambda)=g(As-\lambda).
\]
The candidate in \eqref{eq:step-period} is therefore \((Vg+B)(s)\). Its support is contained in \(\Omega\), so it equals \(P_q(Vg+B)(y)\). In both formulas, clipping leaves the candidate unchanged when \(s\in Q_0\), since \(\theta(y)=1\). When \(s\notin Q_0\) the candidate is zero.
\end{proof}

For the cascade, put \(U_r=U_{\gamma_r}\) as in \Cref{sec:vectorization}. We apply \Cref{lem:periodization} at \(y=x+c\) and use the fixed index rule \eqref{eq:address}.

Put \(\beta_r=\norm{B_r}_\infty\) and \(a_r=\sum_{\lambda\in J_*}\norm{C_\lambda^{[r]}}_{\infty\to\infty}\). For normalization choose nondecreasing scales in physical-stage order by
\begin{equation}
\label{eq:scales}
 S_0=\max\{1,\norm{f}_\infty\},\qquad S_{r+1}=\beta_r+\max\{1,a_r\}S_r.
\end{equation}
The estimate \(\norm{\gamma_{r+1}}_\infty\le a_r\norm{\gamma_r}_\infty+\beta_r\) gives \(\norm{\gamma_r}_\infty\le S_r\). With \(u_r=U_r/S_r\), \Cref{lem:periodization} and \eqref{eq:address} yield
\begin{align}
 u_0(x)_c&=\clip(f(\sigma(x+c))/S_0;\theta(x+c)),\label{eq:terminal}\\
 u_{r+1}(x)_c&=\clip\Bigl(\sum_{\lambda\in J_*}\frac{S_r}{S_{r+1}}C_\lambda^{[r]}
                    u_r(Ax)_{\kappa(c,\lambda)}
                    +\frac{B_r(\sigma(x+c))}{S_{r+1}};\theta(x+c)\Bigr).\label{eq:normalized}
\end{align}
The normalized mask matrix has induced max norm at most \(a_r S_r/S_{r+1}\le1\), and \(S_{r+1}^{-1}\le1\). All stored components are bounded by one. In the atlas construction the normalization also controls the unsafe chart components and the auxiliary branch sums. Here the bound is obtained directly from the mask norm. Every clipping height belongs to \([0,1]\).

For physical evaluation let \(x_0\) be the coordinate clamp of \(t\) to \(Q_0\). Since \(x_0\in Q_0\), \(U_n(x_0)_0=\gamma_n(x_0)\). If \(t\notin Q_0\), then \(x_0\in\partial Q_0\), and both values \(\gamma_n(t)\) and \(\gamma_n(x_0)\) are zero. It follows that
\begin{equation}
\label{eq:physical}
 \gamma_n(t)=S_n u_n(x_0)_0
\end{equation}
for every physical input. Thus physical evaluation needs only the zero slot of the final vector.

For the scalar dyadic window \([0,L]\), the general separation conditions \eqref{eq:separation} hold with \(q=2L+1\), \(Q_0=[-1/8,L+1/8]\) and \(Q_1=[-1/4,L+1/4]\). Here \(Q_1-Q_1=[-L-1/2,L+1/2]\) and \(\Omega-2Q_1+J_*\subset[-2L-1/2,2L+1/2]\). For the two-tap mask of \Cref{ex:dyadic}, the three-slot recursion \eqref{eq:normalized} has the form
\[
 u_{r+1}(x)=\clip\Bigl(\frac{S_r}{S_{r+1}}M_ru_r(2x)
       +\frac{\hat B_r(x)}{S_{r+1}};\Theta(x)\Bigr),
\]
where \(M_r\) is the matrix in \Cref{ex:dyadic} with \(a=C_0^{[r]}\) and \(b=C_1^{[r]}\), \(\hat B_r(x)=(B_r(\sigma(x+c)))_{c=0}^2\), and \(\Theta(x)=(\theta(x+c))_{c=0}^2\).

The same indexing rule applies when the dilation couples the coordinates.

\begin{example}[A coupled dilation]
\label{ex:shear}
Take
\[
 A=\begin{pmatrix}2&1\\0&2\end{pmatrix},\qquad
 J_*=\{0,1\}^2,\qquad \Omega=[-1,1]\times[0,1].
\]
For scalar masks the refinement step is
\[
 (Vg)(t_1,t_2)=\sum_{\lambda\in\{0,1\}^2} C_\lambda g(2t_1+t_2-\lambda_1,2t_2-\lambda_2).
\]
For this dilation, \cite[Example~2.2]{atlas} describes the four inverse branches of the torus map and the six ordinary fundamental-square branch polygons. In the cyclic construction there is no need for a partition into these polygons. The inverse dilation sends \((s_1,s_2)+\lambda\) to
\( ((s_1+\lambda_1)/2-(s_2+\lambda_2)/4, (s_2+\lambda_2)/2)\), which belongs to \(\Omega\) for \(s\in\Omega\) and \(\lambda\in J_*\). We obtain nested boxes \(Q_0,Q_1\) by padding \(\Omega\) by \(1/8\) and \(1/4\), respectively, in each coordinate. Then \(\Omega-AQ_1+J_*\) is contained in \([-19/4,19/4]\times[-5/2,5/2]\), so \eqref{eq:separation} holds with \(q=5\). There are 25 vector slots, indexed by \((i,j)\in\{0,\ldots,4\}^2\). The mask action on the source state \(v\) is
\[
 (M_rv)_{i,j}=\sum_{\lambda\in\{0,1\}^2}
 C_\lambda^{[r]}v_{2i+j-\lambda_1,\,2j-\lambda_2},
\]
where both indices are taken modulo 5. The shear appears as the term \(j\) in the first index. As in the dyadic example, the only remaining dependence on the residual point in the homogeneous update is through the clipping heights.
\end{example}

\section{Exact network realization}
\label{sec:proof}

The network first follows the residual orbit \(x_0,Ax_0,\ldots,A^nx_0\) forward, storing enough information to retrace it, and then evaluates the recursion \eqref{eq:normalized} along the reversed orbit. We use the polyhedral torus controller of \cite[Proposition~3.1]{atlas} and the backward replay of \cite[Section~5.3]{atlas}. The same CPwL extension and exact realization facts apply to the periodized readouts \cite{arora,relu-fem}. We recall the necessary maps in our coordinates.

Let \(D_1=\{(u,v)\in\R^2:|u|+|v|=1\}\). Define \(e:\R/\Z\to D_1\) to be the piecewise affine homeomorphism taking \([0],[1/4],[1/2],[3/4]\) to \((1,0),(0,1),(-1,0),(0,-1)\), in that order. On the torus \(\T_q=\R^d/q\Z^d\) put
\[
 \iota([x])=(e([x_1/q]),\ldots,e([x_d/q]))\in X:=D_1^d.
\]
The polyhedral torus \(X\) is denoted by \(\Gamma\) in \cite{atlas}, whereas here \(\Gamma\) is a period lattice. The maps \([x]\mapsto[Ax]\), \([x]\mapsto\sigma(x+c)\) and \([x]\mapsto\theta(x+c)\) are piecewise affine in lattice coordinates, with finitely many pieces on a fundamental box. Subdivide that box into the affine pieces of the embedding and all these maps, including the image embedding \(\iota([Ax])\). The resulting maps on \(X\) are CPwL. By the CPwL extension property, there exist globally finite CPwL maps \(\FF,\Sigma_c,\Theta_c\) satisfying
\begin{equation}
\label{eq:readout}
 \FF(\iota([x]))=\iota([Ax]),\qquad
 \Sigma_c(\iota([x]))=\sigma(x+c),\qquad
 \Theta_c(\iota([x]))=\theta(x+c).
\end{equation}
We call \(\FF\) the residual controller. We take \(0\le\Theta_c\le1\) globally, by clamping its extension. All these maps are fixed by the geometric data. The initialization \(t\mapsto\iota([x_0])\) is finite CPwL since \(x_0\) ranges over the compact box \(Q_0\). With a general lattice basis, \(Y\Sigma_c\) is used as the physical input to the prescribed profile network.

The residual-memory lift of \cite[Theorem~5.3]{atlas} has the form \(\MM(z,m)=(\FF(z),am+bz)\) on \(X\times[-1,1]^{2d}\), with fixed positive \(a,b\) chosen by predecessor separation. Its inverse has a globally defined finite CPwL extension \(\PP\) with \(\PP\MM=\mathrm{id}\) on \(X\times[-1,1]^{2d}\). This is the case \(\varphi(x)=x\) of \Cref{lem:memory}, whose proof is independent of this section. From \(Z_0=(\iota([x_0]),0)\) form \(Z_j=\MM^j Z_0\). Then \(\PP^k Z_n=Z_{n-k}\), and the first coordinate block of \(Z_j\) is \(\iota([A^j x_0])\). The smaller memory dimension in Section~\ref{sec:memory} is available for either representation.

As in \cite{atlas}, we keep separate signed-channel interfaces between modules, using \(v=\ReLU(v)-\ReLU(-v)\). This preserves the coefficients of the prescribed networks up to duplication and signs. Parallel copies of a prescribed network incur its depth once.

Combining backward replay with the periodized recursion \eqref{eq:normalized} gives the following alternative proof of \cite[Theorem~6.4]{atlas}.

\begin{theorem}
\label{thm:main}
Let the seed and forcing profiles in \eqref{eq:operators} have prescribed exact ReLU realizations of widths \(w_f,w_r\) and depths \(\ell_f,\ell_r\), respectively. For every \(n\ge1\) the iterate \(\gamma_n\) has an exact ReLU realization \(N_n:\R^d\to\R^p\) satisfying
\begin{equation}
\label{eq:architecture}
\begin{aligned}
 \width(N_n)&\le C\max\{w_f,w_0,\ldots,w_{n-1}\},\\
 \depth(N_n)&\le Cn+\ell_f+\sum_{r=0}^{n-1}\ell_r.
\end{aligned}
\end{equation}
Outside copies of the prescribed seed and forcing networks, all weights and biases are bounded in absolute value by
\begin{equation}
\label{eq:weights}
 C\Bigl(1+\norm f_\infty+\max_{0\le r<n}m_r+\max_{0\le r<n}\norm{B_r}_\infty\Bigr),
\end{equation}
where \(C\) depends only on \(\Lambda,A,p,J_*,K\). In the copies, signed interfaces may duplicate weights and change their signs.
\end{theorem}
\begin{proof}
Use the support window and fixed geometric modules from above. Starting at the physical input \(t\), initialize \(Z_0\) from the clamped input \(x_0\) and apply \(n\) copies of the memory update to obtain \(Z_n\). The cost is fixed width and depth \(O(n)\).

Put \(x_j=A^j x_0\). At \(Z_n\), evaluate \(u_0(x_n)\) by \eqref{eq:terminal}, with the seed network applied in parallel to the \(q^d\) readouts \(\Sigma_c\) of the first coordinate block. The vector has norm at most one. We retain the memory state and this profile vector in signed channels.

For \(j=n-1,\ldots,0\), first recover \(Z_j=\PP Z_{j+1}\), and let \(r=n-1-j\). The profile vector currently stored is \(u_r(x_{j+1})\). With \(x_{j+1}=Ax_j\), compute \eqref{eq:normalized} from the readouts of \(Z_j\), the stored vector and \(q^d\) parallel copies of the prescribed network for \(B_r\). The linear combination, normalization and componentwise clipping are finite ReLU modules of fixed architecture. Thus the first backward step uses physical stage \(0\), and the last uses stage \(n-1\). By induction the resulting profile vector is exactly \(u_n(x_0)\).

The coefficients of the normalized linear combinations are bounded by one. Each clip uses a fixed two-layer construction. The seed and forcing readouts use \(q^d\) parallel copies of the respective prescribed networks, with fixed geometric and signed-channel overhead. Their widths are bounded by fixed multiples of the prescribed widths, and their depths are bounded by the prescribed depths plus a constant. All other operations in each stage use fixed architecture and uniformly bounded coefficients.

It remains to restore the factor in \eqref{eq:physical}. Since \(S_r\ge1\),
\begin{equation}
\label{eq:scale-ratio}
 S_n=S_0\prod_{r=0}^{n-1}\frac{S_{r+1}}{S_r},\qquad
 0<\frac{S_{r+1}}{S_r}\le 1+|J_*|m_r+\beta_r.
\end{equation}
Select slot zero and restore the scale through successive positive scalar multiplications on signed channels, including the factor \(S_0\le1+\norm f_\infty\). The cost is width \(2p\) and depth at most \(n+1\). The coefficient bound follows from the scale ratios, and the architecture estimates follow by counting the fixed modules and the prescribed network copies. The identity \eqref{eq:physical} gives exactness on all of \(\R^d\).
\end{proof}

The uniform-forcing, stationary and fixed-span consequences are the same as in \cite[Corollaries~6.5--6.7]{atlas}. Uniformly bounded forcing-network widths and depths give fixed width and depth \(O(n)\) for fixed seed, irrespective of mask magnitudes. If the forcing widths, depths, coefficients and mask magnitudes are uniformly bounded, the forcing amplitudes are also uniformly bounded on the common support, and every network coefficient is bounded independently of the horizon. This includes the stationary homogeneous and affine cases.

For a prescribed sequence of dilations from a fixed finite family of lattice endomorphisms with a common invariant support window, choose the separation conditions \eqref{eq:separation} simultaneously for that family. In the forward pass use \(x_{j+1}=A_{n-1-j}x_j\) and the corresponding memory blocks, and apply their inverses in reverse order during replay. The stage matrix uses \(A_r c-\lambda\) modulo the chosen period lattice. The proof and bounds are unchanged, with constants depending on the family and the common window. See \cite[Proposition~6.8 and the discussion following it]{atlas} for the common-window criterion and its limitations.

\section{Choice of period lattice}
\label{sec:smaller-period}

The index \([\Lambda:\Gamma]\) counts the vector slots in the cyclic representation, so a denser period lattice requires less storage. The two identities in \eqref{eq:period-lattice-change} suggest two ways of computing \(P_\Gamma(Vg)\) from \(P_\Gamma g\). In \Cref{sec:periodization} we apply the mask first. This gives \(P_{A^{-1}\Gamma}(Vg)\), and clipping removes the copies of \(Vg\) with shifts outside \(\Gamma\). Alternatively, we can first recover \(P_{A\Gamma}g\) from \(P_\Gamma g\), by removing the copies of \(g\) with shifts outside \(A\Gamma\), and then apply the mask. The second order requires separation of the copies of \(g\) only, which permits a denser lattice, at the cost of clipping the source values of the individual mask terms. If Lipschitz bounds on the profiles are available, the copies of \(g\) may touch. The three versions are summarized in \Cref{tab:versions}, where \(Q_1\) is a padded box and \(Q\) is a closed box, both containing \(\Omega\), and the translates are by \(\Gamma\). The last two columns refer to the shear in \Cref{ex:shear}. They give the numbers of vector slots and upper bounds for the numbers of distinct vector clips in the homogeneous mask update.

\begin{table}[ht]
\centering
\small
\renewcommand{\arraystretch}{1.15}
\begin{tabular}{@{}lllrr@{}}
\hline
localization&separation condition&profile bound&slots&clips\\ \hline
after the mask sum&\((\Omega-\Omega)\cap A^{-1}\Gamma=\{0\}\)&amplitude&25&25\\
termwise&disjoint translates of \(Q_1\)&amplitude&9&36\\
termwise, touching supports&translates of \(Q\) with disjoint interiors&Lipschitz&4&16\\ \hline
\end{tabular}
\caption{Versions of the localization, with slot and clip counts for the shear in \Cref{ex:shear}.}
\label{tab:versions}
\end{table}

Consider first the clipping after the mask sum. A sufficient strict separation condition is
\begin{equation}
\label{eq:strict-period}
 (\Omega-\Omega)\cap A^{-1}\Gamma=\{0\},\qquad A\Gamma\subset\Gamma\subset\Lambda.
\end{equation}
Indeed, the copies of \(Vg\) with shifts in \(A^{-1}\Gamma\) are separated. On the torus modulo \(\Gamma\) a CPwL plateau can be chosen to retain exactly the copies shifted by \(\Gamma\), with transitions in the gaps. Compactness allows a slightly enlarged polyhedral neighborhood of \(\Omega\) on which the quotient lift is single valued, so seed and forcing readouts have fixed cost. The same localization works for additive forcing, whose periodic copies already have period lattice \(\Gamma\). The conditions in \eqref{eq:separation} are a convenient explicit way to obtain the readouts and the mask-sum identity.

We next describe the termwise version, which only uses separation of the support translates. Let \(\Gamma\subset\Lambda\) be a finite-index sublattice with \(A\Gamma\subset\Gamma\). Take a compact box \(Q_0\) containing \(\Omega\) in its interior and a padded box \(Q_1\) whose translates by \(\Gamma\) are disjoint. Let \(\psi\) be a finite CPwL plateau equal to one on \(Q_0\) and zero outside \(\operatorname{int}Q_1\). The function \(\theta_A=P_{A\Gamma}\psi\) is \(A\Gamma\)-periodic with values in \([0,1]\). For \(g\) supported in \(\Omega\) and \(S\ge\norm{g}_\infty\), we have
\begin{equation}
\label{eq:sublattice-gate}
 P_{A\Gamma}g(z)=\clip(P_\Gamma g(z);S\theta_A(z)).
\end{equation}
Indeed, where \(P_\Gamma g(z)\ne0\), the unique translate of \(z\) in the support differs from \(z\) by an element of \(\Gamma\). The cutoff equals one if this element belongs to \(A\Gamma\) and zero otherwise. Both sides vanish wherever \(P_\Gamma g(z)=0\).

With \(\vartheta=P_\Gamma\psi\), and \(\sigma\) a \(\Gamma\)-periodic CPwL lift agreeing with the identity on \(Q_1\), the second identity in \eqref{eq:period-lattice-change} gives
\[
 P_\Gamma(Vg+B)(y)=\sum_{\lambda\in J_*}C_\lambda\clip(P_\Gamma g(Ay-\lambda);S\theta_A(Ay-\lambda))
                 +\clip(B(\sigma(y));\norm{B}_\infty\vartheta(y)).
\]
The lift exists by projecting the separated box onto the polyhedral model of \(\R^d/\Gamma\), then extending its piecewise affine inverse. The cutoff \(\theta_A(Ay-\lambda)\) is \(\Gamma\)-periodic in \(y\). Consequently the normalized recursion and memory construction work as before, with indices in \(\Lambda/\Gamma\), now with one clip for each mask term. For the scalar dyadic window \([0,L]\), the period lattice \((L+1)\Z\) suffices. In \Cref{ex:dyadic}, this reduces the number of slots from three to two. In \Cref{ex:shear}, the padded boxes have disjoint translates by \(3\Z^2\), so nine slots suffice instead of 25.

The clips can be shared among mask terms: at a given residual point \(x\), the needed clipped source values are indexed by the cosets in \(\Lambda/A\Gamma\), since \(P_\Gamma g\) and \(\theta_A\) are both \(A\Gamma\)-periodic. There are thus at most \(|\det A|[\Lambda:\Gamma]\) vector clips, independently of the mask size.

Positive separation can be dispensed with at the expense of using Lipschitz bounds. In lattice coordinates, suppose \(\Omega\subset Q\), where \(Q\) is a closed coordinate box whose translates by \(\Gamma=q\Z^d\) have disjoint interiors. Put
\[
 \rho(z)=\operatorname{dist}_\infty(z,\R^d\setminus\operatorname{int}Q),\qquad
 \rho_A=P_{A\Gamma}\rho.
\]
Here the distance is zero outside the interior of \(Q\), and \(\rho\) is CPwL. If \(g\) is Lipschitz and supported in \(Q\), it vanishes on the boundary, so \(\norm{g(z)}_\infty\le D\rho(z)\) for \(D\ge\operatorname{Lip}(g)\), with the Lipschitz constant taken in the max norms. In place of \eqref{eq:sublattice-gate} we have
\begin{equation}
\label{eq:touching-gate}
 P_{A\Gamma}g(z)=\clip(P_\Gamma g(z);D\rho_A(z)).
\end{equation}
To see this, note that a nonzero value of \(P_\Gamma g\) comes from a unique translate with \(z-\nu\in\operatorname{int}Q\). If \(\nu\in A\Gamma\), the clipping height dominates the value. Otherwise the height is zero. The identity also holds when the periodized value is zero, including at touching boundaries. Inserting \eqref{eq:touching-gate} into \eqref{eq:period-lattice-change} gives the same termwise recursion, with \(D\rho_A\) in place of \(S\theta_A\). The scalar dyadic case with window \([0,L]\) can use \(q=L\).

For the readouts when support windows touch, use the safe-cover construction of \cite[Proposition~3.3]{atlas} on the torus modulo \(\Gamma\). On each safe chart a fixed finite sum of translated values of the profile computes its periodization. The local candidates agree on overlaps, and the safe selector gives the exact periodized value. This uses a fixed number of copies of the prescribed network, with fixed CPwL overhead. Physical evaluation uses the clamp to \(Q\), since the continuous profile vanishes on its boundary.

For the normalized recursion one may choose \(S_0=1+\norm{f}_\infty+\operatorname{Lip}(f)\) and
\[
 S_{r+1}=1+\beta_r+\operatorname{Lip}(B_r)
       +|J_*|m_r\max(1,\norm A_{\infty\to\infty})S_r.
\]
These scales dominate both the amplitudes and Lipschitz constants of the physical profiles. The normalized clip heights in \eqref{eq:touching-gate} can then be taken to be \(\rho_A\). The architecture and backward replay estimates are unchanged in order, and the rescaling factors are uniformly bounded in the stationary case. In the general nonautonomous case the coefficient bound obtained in this way includes the Lipschitz constants of the forcing profiles, in contrast to \eqref{eq:weights}.

\begin{example}[Storage for the shear]
\label{ex:shear-storage}
For the window and dilation of \Cref{ex:shear}, the lattice \(5\Z^2\) attains the least possible index among invariant period lattices satisfying \eqref{eq:strict-period}. To see this, write a finite-index sublattice of \(\Z^2\) with generators \((a,0),(b,c)\), where \(a,c>0\) are integers and \(0\le b<a\). Invariance under the shear gives \((A-2I)(b,c)=(c,0)\), hence \(a\mid c\). Strict separation implies that no nonzero point of the period lattice lies in \(A(\Omega-\Omega)\). This set contains \([-4,4]\times\{0\}\), so \(a\ge5\) and \(c\ge a\). Thus the index \(ac\ge25\), and \(5\Z^2\) attains it. For strict separation of the original support translates alone the same argument with \([-2,2]\times\{0\}\) gives the least index nine, attained by \(3\Z^2\). If touching is allowed, \(2\Z^2\) separates the interiors and gives four vector slots. In fact the same argument gives \(a\ge2\) for interior separation, so four is the minimum index in this case.

For comparison, apply the storage-window definition of \cite[Section~4.1]{atlas} to this same \(\Omega\), using the product charts (centers \(0,1/2\) in each coordinate) or the three diagonal charts (centers \((1/2+k/3)(1,1)\), \(k=0,1,2\)). With a sufficiently small positive safe margin, the union of the required lattice indices has six elements in either choice: the product choice gives \(\{-1,0,1\}\times\{0,1\}\), and the diagonal choice gives \(\{-2,-1,0\}\times\{-1,0\}\). Each chart stores this common window.
This gives 24 vector profile slots for the product charts and 18 for the diagonal charts, compared with 25, 9 and 4 for the periodized versions in \Cref{tab:versions}. The termwise versions use a separate readout of the forcing. These counts refer to the particular transport constructions and a common physical window. The total network width also depends on the readouts and, for the atlas, on the additional branch candidates and selector operations.
\end{example}

\section{Forward adjoint realization}
\label{ss:forward-adjoint}

When $B_r=0$, the periodized recursion can also be evaluated by propagating covectors forward, as in the earlier homogeneous constructions \cite{refinable,loop}. The main point here is that clipping can be transferred from a profile vector to a covector in the pairing.

Identify $(\R^p)^{\mathcal C}$ with $\R^N$, where $N=pq^d$. Let $M_r$ denote the mask matrix, $(M_rw)_c=\sum_{\lambda\in J_*}C_\lambda^{[r]}w_{\kappa(c,\lambda)}$, and put $T_r=(S_r/S_{r+1})M_r$. Thus $\norm{T_r}_{\infty\to\infty}\le1$. Write $\Theta(x)$ for the vector of clipping heights $\theta(x+c)$, repeated for the $p$ coordinates of each slot. The space $E(x)\subset\R^N$ consists of vectors whose slots vanish whenever $(x+c+q\Z^d)\cap\Omega=\varnothing$. Every element of $E(x)$ is the vector of periodized values at $x$ of some bounded function supported in $\Omega$, since each occupied slot corresponds to a distinct physical point. This applies to individual coordinate vectors in $E(x)$.

If $w\in E(Ax)$ and $\norm w_\infty\le1$, the proof of \Cref{lem:periodization} with the normalized mask shows that $(T_rw)_i=0$ whenever $0<\Theta_i(x)<1$. We infer that $\clip(T_rw;\Theta(x))=\tilde T_r(x)w$, where
\[
 \tilde T_r(x)=\operatorname{diag}(\Theta(x))T_r.
\]
The map $\tilde T_r(x)$ takes $E(Ax)$ into $E(x)$ and has induced max norm at most one. The product defining $\tilde T_r(x)$ is useful for the algebraic argument. For the network, we use the identity
\begin{equation}
\label{eq:adjoint-clip}
 \langle v,\tilde T_r(x)w\rangle=\langle T_r^{\mathsf T}\clip(v;\Theta(x)),w\rangle,
 \qquad \norm v_1\le1.
\end{equation}
Indeed, in a coordinate with height one both clips are inactive, at height zero both contributions vanish, and at fractional height $(T_rw)_i=0$. The adjoint update in \eqref{eq:adjoint-clip} is CPwL, and
\[
 \norm{T_r^{\mathsf T}\clip(v;\Theta(x))}_1\le\norm{T_r^{\mathsf T}}_{1\to1}\norm v_1\le\norm v_1.
\]
Here the bound on the transpose is the dual of the max norm bound for $T_r$.

To obtain the output, let $x_j=A^jx_0$, with $x_0$ as in \eqref{eq:physical}, and put $h=u_0(x_n)$. For an output coordinate, let $\eta$ denote the corresponding coordinate vector in slot zero. By the homogeneous form of \eqref{eq:normalized}, its normalized value is
\[
 \langle \eta,\tilde T_{n-1}(x_0)\tilde T_{n-2}(x_1)\cdots \tilde T_0(x_{n-1})h\rangle.
\]
First advance the residual controller $\FF$ for $n$ steps, carrying the initial residual, and evaluate $h$ by \eqref{eq:terminal}. Restart the residual orbit at $x_0$ and, for $k=1,\ldots,N$, propagate the covectors
\begin{equation}
\label{eq:adjoint-iteration}
 v_0^{(k)}=h_k \eta,\qquad
 v_{j+1}^{(k)}=T_{n-1-j}^{\mathsf T}\clip(v_j^{(k)};\Theta(x_j)),\qquad 0\le j<n.
\end{equation}
All their $1$-norms are at most one. If $h_k\ne0$, the $k$-th coordinate vector $\eta_k$ belongs to $E(x_n)$. Applying the primal maps to $\eta_k$ in the reverse order of the residual points gives intermediate vectors in the appropriate spaces $E(x_j)$, all bounded by one. Thus repeated application of \eqref{eq:adjoint-clip} gives
\[
 (v_n^{(k)})_k=h_k\langle \eta,\tilde T_{n-1}(x_0)\cdots \tilde T_0(x_{n-1})\eta_k\rangle.
\]
For $h_k=0$ this identity holds because the covector stays zero. By linearity of the primal product, the required normalized output is $\sum_{k=1}^N(v_n^{(k)})_k$. The decomposition into terminal coordinates justifies the use of the clipped adjoint, which need not be linear on arbitrary covectors.

The two forward passes require fixed width and $O(n)$ depth for a fixed seed, since $N$ is fixed. With a prescribed seed network the estimates of \Cref{thm:main} include its width and depth as before. For vector output, the $p$ coordinate calculations can be run in parallel. The initialization in \eqref{eq:adjoint-iteration} and the final coordinate sum are linear, and the same restoration of $S_n$ as in \eqref{eq:scale-ratio} yields the coefficient bound of \Cref{thm:main}. This homogeneous construction avoids the memory maps $\MM,\PP$ entirely. For affine refinement, moving the clip in the pairing produces the additional term $\langle\clip(v;\Theta(x)),\hat B_r(x)/S_{r+1}\rangle$, with $\hat B_r(x)=(B_r(\sigma(x+c)))_{c\in\mathcal C}$. Both entries of this pairing depend on the input. The pairing is therefore in general not a CPwL function of the input, and a ReLU network cannot compute it exactly. In the backward primal recursion of \Cref{sec:proof} the forcing enters by addition, as in \cite[Section~6]{atlas}.

\begin{remark}[Absorbing the forcing]
\label{rem:absorption}
An affine cascade with a fixed forcing profile \(B\ne0\) can sometimes be rewritten as a homogeneous one of larger dimension, by adjoining a finite family of compactly supported CPwL functions which reproduces itself under refinement, and from which \(B\) is obtained in one refinement step. For \(\Lambda=\Z^d\) and \(A=2I\), this is possible if the breaks of \(B\) lie on the hyperplanes \(x_i\in(2b)^{-1}\Z\) and \(x_i-x_j\in(2b)^{-1}\Z\) for some \(b\in\mathbb N\). These hyperplanes triangulate \(\R^d\), and one can adjoin the hat functions of the coarser triangulation with \(b\) in place of \(2b\), up to integer translations.

Such a reduction requires that \(A^k=cI\) for some integers \(k\ge1\) and \(c\). To see this, note that the images under \(A,A^2,\ldots\) of the facets along which the gradient of \(B\) jumps must all lie in one set, consisting of finitely many \((d-1)\)-dimensional polytopes and their lattice translates. Only finitely many normal directions occur in this set, so the normals of the facets are eigenvectors of a power \((A^{\mathsf T})^k\). They span \(\R^d\), since \(B\) has compact support. If they belonged to more than one eigenvalue, then \(B\) would be a sum of two functions depending on complementary groups of variables in suitable coordinates, and compact support would give \(B=0\).

If \(A^k=cI\), then grouping \(k\) refinement steps gives a scalar dilation, whose residual dynamics is coordinatewise as in the tensor-product construction of \cite{tensor}, see also \cite[Example~1.1]{atlas}. Thus the forcing can be absorbed only for dilations whose coupling can be removed by grouping. For the shear of \Cref{ex:shear}, neither reduction is available.
\end{remark}

\section{Memory dimension and conditioning}
\label{sec:memory}

The residual-memory lift is common to the atlas and periodized constructions. We record a general form of the lift which permits a lower-dimensional code. Its proof is the predecessor-separation argument of \cite[Lemma~5.1 and Theorem~5.3]{atlas} applied to the code rather than the full residual embedding.

\begin{lemma}[Reversible extension]
\label{lem:memory}
Let \(X\subset\R^D\) be a nonempty compact finite polyhedron and \(F:X\to X\) a locally injective CPwL map. Let \(\varphi:X\to\R^k\) be CPwL with \(\norm{\varphi}_\infty\le1\) and suppose that \(\varphi(x)\ne \varphi(x')\) for every distinct pair with \(F(x)=F(x')\). There are constants \(a,b>0\), \(a+b<1\), such that the map
\begin{equation}
\label{eq:memory}
 M(x,m)=(F(x),a m+b \varphi(x))
\end{equation}
is injective on \(Z=X\times[-1,1]^k\) and maps \(Z\) into itself. Both \(M\) and its inverse on \(M(Z)\) admit globally finite CPwL extensions. In particular one can choose fixed such maps \(\MM,\PP\) with \(\PP\MM=\mathrm{id}\) on \(Z\).
\end{lemma}
\begin{proof}
The set of distinct equal-image pairs is compact. Indeed, if a sequence of such pairs converged to \((x,x)\), both entries would eventually lie in a neighborhood of injectivity at \(x\). Hence, if this set is nonempty, there is a minimum \(\delta>0\) of \(\norm{\varphi(x)-\varphi(x')}_\infty\) over it. Choose \(a,b>0\) with \(a+b<1\) and \(2a<b\delta\), omitting the latter condition when the set is empty. Invariance follows from \(\norm{a m+b \varphi(x)}_\infty\le a+b\). If \(M(x,m)=M(x',m')\) and \(x\ne x'\), the memory equation would give \(b\delta\le a\norm{m-m'}_\infty\le2a\). Thus \(x=x'\) and \(m=m'\).

On each polytope of a finite subdivision of \(Z\), \(M\) is affine and injective, so the inverse on its image is affine there. The image is a finite union of polytopes and these inverse formulas agree on intersections. The inverse is continuous by compactness and injectivity. A common polyhedral subdivision and the CPwL extension property now give the asserted maps.
\end{proof}

For the diamond embedding, the memory in the main construction has dimension \(2d\). It is possible to separate the predecessors by a code in just two coordinates.

\begin{proposition}
\label{prop:two-memory}
Let \(A\) be a nonsingular integer matrix with \(|\det A|\ge2\). The torus map \([x]\mapsto[Ax]\) admits a reversible extension of the form in \Cref{lem:memory} with \(k=2\). No continuous injective map of the form \((y,s)\mapsto([Ay],h(y,s))\) on \(\T_q\times K_0\), with nonempty compact \(K_0\subset\R\) and real-valued continuous \(h\), exists.
\end{proposition}
\begin{proof}
Use lattice coordinates \(z=x/q\) modulo \(\Z^d\). The finite kernel \(A^{-1}\Z^d/\Z^d\) contains every possible difference of distinct predecessors. For each nonzero coordinate difference \(\xi\) occurring in this finite set, \(\min_{t\in\R/\Z}\norm{e(t+\xi)-e(t)}_\infty>0\) by injectivity and compactness. Let \(\delta>0\) be the minimum of these finitely many positive numbers. Define
\[
 \varphi([x])=\sum_{i=1}^d R^{i-1}e([x_i/q]),\qquad R>1+2/\delta.
\]
For distinct equal-image points, let \(j\) be the largest index at which their coordinate classes differ. The difference of the corresponding terms in the sum has norm at least \(R^{j-1}\delta\), while the sum of preceding differences has norm at most \(2(R^{j-1}-1)/(R-1)\). Thus \(\varphi\) separates the predecessors. It is CPwL on the diamond model, and after dividing by its fixed max norm bound it satisfies the hypotheses of \Cref{lem:memory}.

For the lower bound, let \(g\) be translation by a nonzero element of the torus kernel, of finite order \(l\ge2\). If the stated product map were injective, the compact sets \(h(y,K_0)\) and \(h(gy,K_0)\) would be disjoint for every \(y\). Their minima would therefore differ. The function \(\mu(y)=\min_{s\in K_0}h(y,s)\) is continuous, so the continuous nonzero function \(\mu(y)-\mu(gy)\) has constant sign on the connected torus. Following the \(g\)-orbit of length \(l\) gives a strict cyclic chain of inequalities, a contradiction.
\end{proof}

Reducing the memory dimension by this weighted sum can require a much smaller contraction parameter \(a\).
The exponential lower bound for the conditioning of backward replay in \cite[Section~5.3]{atlas} is obtained by varying the memory over the full state space, and trajectories with zero initial memory are left there for a separate analysis. For the original code \(\varphi(x)=x\), an exponential lower bound holds for these trajectories as well.
In fact, take distinct residuals \(z,z'\in X\) with \(\FF(z)=\FF(z')\) and initial memories zero. After \(n\) steps the residuals coincide and the memories differ by \(ba^{n-1}(z-z')\). Exact backward replay recovers \(z,z'\), so the Lipschitz constant of the map recovering the initial residual from the terminal state is at least \(a^{-(n-1)}/b\) on this pair.

In the atlas construction, the physical input is clamped to a lattice parallelotope \cite[Section~6.3]{atlas}, which contains representatives of all residual points. Hence every pair of this kind arises from two physical inputs. In the periodized construction, the trajectories start from residuals of points in the box \(Q_0\), which need not cover the enlarged torus. In \Cref{ex:dyadic,ex:shear}, with the boxes chosen in \Cref{sec:periodization}, no two distinct points of \(Q_0\) have the same image on the enlarged torus, but there are distinct points whose residuals first coincide after two steps. Let \(z,z'\) be the residuals of such a pair and let \(z_1=\FF(z)\), \(z_1'=\FF(z')\). For \(n\ge2\) the memories after \(n\) steps differ by \(ba^{n-2}(a(z-z')+z_1-z_1')\), which is nonzero because the memory map is injective. Hence the Lipschitz constant is bounded below by \(Ca^{-n}\), with \(C>0\) independent of \(n\), for physical inputs in these examples as well.

These bounds concern the recovery of the residuals. The function computed by the exact network is \(\gamma_n\), whose sensitivity to physical input perturbations is a separate matter. Numerical stability under perturbation of internal states and coefficients is not addressed by the exact realization theorem.

\section{Concluding remarks}
\label{sec:conclusions}

The periodized representation separates the finite matrix action of refinement from the localization of the physical profile. A sufficiently sparse period lattice replaces the residual-dependent transition matrices by a fixed matrix at each stage, followed by clipping with an amplitude bound. This applies to general expansive lattice endomorphisms, including those that couple the coordinates. Backward residual replay permits the same construction for affine and nonautonomous cascades, while forward adjoint evaluation is available for homogeneous cascades.

The choice of period lattice influences the number of stored components and the cost of localization. Smaller periods and touching support windows offer alternatives with more clipping operations or additional slope bounds. The cyclic representation also gives a linear description of the classical cascade with a fixed support window: on the vectors arising from bounded functions supported in \(\Omega\), the clipping step agrees with multiplication by the localization cutoff. This suggests studying the resulting continuous matrix cocycle over the enlarged torus. Further quantitative questions concern the total width of the realizations and their stability under perturbations of internal states.

\section*{Acknowledgments}
This work was supported by the Natural Sciences and Engineering Research Council of Canada through Discovery Grant RGPIN-2020-04389.

\end{document}